\documentclass[11pt,letterpaper]{amsart}

\usepackage{amsfonts}
\usepackage{amsthm}
\usepackage{amsmath}
\usepackage{amssymb}
\usepackage{amscd}
\usepackage{inputenc}
\usepackage{t1enc}
\usepackage[mathscr]{eucal}
\usepackage{indentfirst}
\usepackage{graphicx}
\usepackage{graphics}
\numberwithin{equation}{section}
\usepackage{epstopdf} 
\usepackage{multirow}
\usepackage{mathtools}
\usepackage{caption}
\usepackage{setspace}
\usepackage[leqno]{amsmath}
\usepackage{tikz}
\usepackage{placeins}

\usepackage[style=alphabetic, backend=bibtex]{biblatex}
\usepackage[cache=false]{minted}
 
\newcommand{\bibhack}[1]{}

\theoremstyle{plain}
\newtheorem*{theorem*}{Theorem}
\newtheorem*{cor*}{Corollary}
\newtheorem*{lem*}{Lemma}
\newtheorem{Th}{Theorem}[section]

 \theoremstyle{definition}
\newtheorem{Def}[Th]{Definition}
\newtheorem*{Def*}{Definition}

\newtheorem{Rem}[Th]{Remark}

\newtheorem{problem}[Th]{Problem}
\newtheorem{Ex}[Th]{Example}

\theoremstyle{plain}
\newtheorem{innercustomgeneric}{\customgenericname}
\providecommand{\customgenericname}{}
\newcommand{\newcustomtheorem}[2]{%
  \newenvironment{#1}[1]
  {%
   \renewcommand\customgenericname{#2}%
   \renewcommand\theinnercustomgeneric{##1}%
   \innercustomgeneric
  }
  {\endinnercustomgeneric}
}

\newcustomtheorem{customthm}{Theorem}
\newcustomtheorem{customtheorem}{Theorem}
\newcustomtheorem{customlemma}{Lemma}
\newcustomtheorem{customcor}{Corollary}
\newcustomtheorem{customconj}{Conjecture}

\newcommand{\R}{\mathbb{R}}

\newcommand{\cp}{\mathbb{CP}}

\newcommand{\g}{\mathfrak{g}}

\newcommand{\gd}{\dot \gamma}

\begin{document}

\title{Hidden Symmetries of Lie Groups}

\author[J. Nienhaus]{Jan Nienhaus$^1$}

\subjclass[2020]{Primary 53C35; Secondary 53D25, 43A77, 13A50}

\begin{abstract}
"Hidden Symmetries" of a Riemannian manifold are polynomial invariants of the geodesic flow that are not polynomials in Killing fields. Also known as irreducible Killing tensors, the question of whether they exist remains open even for classes of spaces as highly structured as symmetric spaces.

By introducing a new global approach, we classify the Killing tensors on symmetric spaces of group type, in particular ruling out any Hidden Symmetries. According to the machine, the approach also resolves the general problem without too much additional effort; this paper only contains the human mathematics.

Not AI.
\end{abstract}
\maketitle

\section{Introduction} 

The origins of the Hidden Symmetry question is with \cite{Carter}, where Carter found an invariant of the geodesic flow on the rotating Kerr spacetime that allowed him to solve the geodesic equation. Penrose and Walker \cite{penrose} later identified a $2$-tensor $T$ such that Carter's invariant is exactly $T(\dot \gamma, \dot \gamma)$. This success led people, first in the physics, later also in the mathematics community, to ask when such tensors exist. It is classical that for every Killing field $X$, the function $\langle \dot \gamma, X\rangle$ is such an invariant (this is in fact a characterization of Killing fields), and so are any polynomial expressions in these functions.

Any other solutions are called \textit{Hidden Symmetries}. They are tensors $T$ such that $T(\gd, \ldots, \gd)$ is constant along every geodesic $\gamma$, i.e. $\nabla_{\gd} T(\gd, \ldots, \gd)=0$. Since $T(\gd, \ldots, \gd)$ depends only on the fully symmetric part of $T$, we may assume $T$ is symmetric, and obtain:

\begin{Def}
    A Killing Tensor of degree $d$ is a symmetric tensor field $T\in Sym^d(T^*M)$ such that $(\nabla T)^{sym}=0$.
\end{Def}

For $d=1$, one may write $T=\langle\cdot, X\rangle$ and see the equation is equivalent to $\langle \nabla_v X, w\rangle = -\langle \nabla_w X,v\rangle$, i.e. to $X$ being a Killing field; this motivates the name.

\begin{problem}[The Hidden Symmetry Problem]
    Given $(M, g)$, decide whether all Killing tensors are polynomials in Killing fields. If not, describe those that are not.
\end{problem}

The most studied case is where $M$ is a riemannian symmetric space. When $M$ has constant sectional curvature $1$, the question was fully settled in the 80s \cite{takeuchi, thompson, ST1983}, there are no Hidden symmetries. Reinterpreting Killing tensors\footnote{actually, conformal Killing tensors} as symbols of differential operators commuting with the Laplacian, Eastwood revisited the problem in the early 2000s and settled $S^n$ \cite{eastwood1} and $\cp^n$ \cite{eastwood2}, see also \cite{ST1985}. A separate approach through jet analysis \cite{Wolf1998,MSS2017,HTY2018,GL2019} has recently picked up some popularity, results include classifications and constructions of Killing tensors in degree 2 \cite{MN2024,EL2026,MN2026,MNN2026,NguyenNikolayevsky} and for all ranks in quaternionic projective spaces \cite{DN2026}. The product case was reduced to irreducible sapces in \cite{MN2025,MN2026}, 

\subsection{Acknowledgements}\,

The main part of this work was carried out when the author was visiting the University of M\"unster in August 2026. The proof is AI-free, with the exception of the observation that the solutions of eq \ref{maineq} were already classified in the literature\footnote{I asked the computer to run some example computations in small representations and it returned with "actually, the problem is completely solved in the literature, see ...". Oops.}. This paper contains no machine-generated text.

The author is supported by the FWO and FNRS under EOS project G0I2222N.
The visit to M\"unster was supported by the Deutsche Forschungsgemeinschaft (DFG, German Research Foundation) under Germany's Excellence Strategy EXC 2044/2 –390685587, Mathematics Münster: Dynamics–Geometry–Structure.

\subsection{Note on recent developments}\,\\

Between completion of the mathematics in this work (Aug 26) and publication of the manuscript, ChatGPT resolved the full problem using a different approach \cite{Jentsch2026}. Knowing there were around half a dozen PhD students currently working on this, I purposefully did not attempt this; now that it doesn't matter any more, AI says the approach developed here also resolves the full problem without too much additional work. We leave this for the future to keep the current manuscript confined to the human contribution.

\section{Killing tensors on Spaces of Group Type}

Consider a compact Lie group $G$. The idea is to consider the Killing equation after a Fourier-transform. For this, for an arbitrary tensor $T\in Sym^d(T^*G)$ and a left-invariant basis $L_i$ of $T^*G$, write $$T=\sum\limits_I f_I L_{i_1}\odot\ldots\odot L_{i_d}$$. Now, by the Peter-Weyl theorem, we can expand the coefficient functions $f_I:G\to \R$ into so-called matrix coefficients. For this, take one copy $V_\pi$ of every irreducible representation $\pi$ of $G$ and a basis $e_i$ of each $V_\pi$. Then the Peter-Weyl theorem says that the collection $\langle\pi(g)e_i, e_j\rangle$ forms a dense ONB of $L^2(G)$ as $\pi, i,j$ vary. Thus 
$$T=\sum\limits_{I, \pi, i,j} T^{\pi,i,j}_I \langle\pi(g)e_i, e_j\rangle L_{i_1}\odot\ldots\odot L_{i_d}$$
for constants $T^{\pi,i,j}_I$. Now the magic happens: We compute the Killing equation, and get 

$$(\nabla T)(X, \ldots, X)=\sum\limits_{I, \pi, i,j} T^{\pi,i,j}_I (\nabla_X\langle\pi(g)e_i, e_j\rangle) L_{i_1}\odot\ldots\odot L_{i_d} (X, \ldots, X)$$

Now $$\nabla_X\langle\pi(g)e_i, e_j\rangle = \frac{d}{dt}\langle\pi(g\cdot exp(tX))e_i, e_j\rangle = \langle \pi(g) d\pi(X)e_i, e_j\rangle$$

Thus $$(\nabla T)(X, \ldots, X)=\sum\limits_{I, \pi, i,j} T^{\pi,i,j}_I \langle \pi(g) d\pi(X)e_i, e_j\rangle L_{i_1}\odot\ldots\odot L_{i_d} (X, \ldots, X)$$

Since, again, the functions $\langle \pi(g)e_i, e_j\rangle$ are orthonormal, in particular linearly independent, this vanishes exactly when $$\sum\limits_i T^{\pi,i,j}_I (L_{i_1}\odot\ldots\odot L_{i_d})(X, \ldots, X) d\pi(X)e_i$$ vanishes for each fixed $\pi, e_j$.

Thus the Killing equations for different representations and different $e_j$ decouple! We may classify solutions one representation at a time.

Fix now $\pi, e_j$, and define $$p_T:\g\to V, p_T(X)=\sum\limits_i T^{\pi,i,j}_I (L_{i_1}\odot\ldots\odot L_{i_d})(X, \ldots, X)e_i.$$ Clearly this is a homogeneous polynomial map of degree $d$, and now the Killing equation takes the simple form 
\begin{align}\label{maineq}
    d\pi(X)p_T(X)=0
\end{align}

\begin{Ex}
    $\pi=triv$.
\end{Ex}
Since $d\pi=0$, every $p_T:\g\to \R$ solves $d\pi(X)p(X)=0$. The algebra of polynomials on $\g$ has basis $\langle X_i, \cdot \rangle$ for a basis $X_i$ of $\g$. There is only one choice for $e_j$ since $V_\pi$ is one-dimensional. The corresponding Killing tensor is exactly the left-invariant extension of $p$, giving us polynomials in left-invariant Killing fields.

\begin{Ex}
    Take $X^R$ a right-invariant Killing field, and $T=\langle\cdot, X^R\rangle$ the corresponding Killing tensor.
\end{Ex}

Let $X_i$ be a left-invariant basis, and $x=X^R(e), x_i=X_i(e)$. Then $T=\sum \langle X^R, X_i\rangle X^*_i =\sum\langle dL_gx, dR_g x_i \rangle X^*_i = \sum \langle Ad_g(x_i), x\rangle X_i^*$. 
Thus $T$ has coefficients concentrated in the representation $\pi=Ad$ with a fixed RHS $e_j=x$, and the polynomial $p_T:\g\to \g$ is exactly $p_T(X)=\sum\limits_i 1\cdot X_i^*(X)X_i=\sum\langle x_i, x\rangle X_i=X$, the identity map $\g \to \g$. More generally, one will find any product of Killing fields with exactly one right-invariant factor in this representation.

\begin{Rem}
    The natural representation for the coefficients of $d$-fold products of right-invariant Killing fields is the $d$-fold tensor product $Ad\otimes\ldots\otimes Ad$. However, these representations are not irreducible for $d\ge 2$, as one can see for example from the fact that $\sum e_i\otimes e_i$ is an invariant vector, giving a copy of the trivial representation in $Ad\otimes Ad$. This corresponds to the fact that the metric itself, which is a Killing tensor of degree $2$, can be written both as a polynomial in left- and in right-invariant Killing fields.
\end{Rem}

Let us return to the general problem. We need to find all polynomials $p:\g\to V$ with $d\pi(X)p(X)=0$. 

These turn out to be classified. Panyushev \cite[Theorem 8.6]{Panyushev2007} proved that the solutions are a free module over the algebra generated by the coordinate functions on $\g$ with a free basis of $Mor_G(\g, V)$ as basis, where $Mor_G$ is the set of $G$-equivariant polynomial functions between two given representations.

As a consequence, an additive basis of the homogeneous solutions is given by products of a polynomial of coordinate functions on $\g$ and a vector from some additive basis of $Mor_G(\g, V)$. As before, polynomials in the coordinate functions will give a left-invariant factor in the Killing tensor.

Take now an element of $Mor_G(\g, V)$, which we may take to be a homogeneous polynomial $\varphi:Sym^d(\g)\to V$, and let $e_j\in V$ be the vector fixed at the beginning. Then $\langle \varphi(\cdot), e_j\rangle = \langle \cdot, \varphi^*(e_j)\rangle$ is a linear functional on $Sym^d(\g)$, and one finds that the corresponding Killing tensor is exactly the right-invariant extension of $\varphi^*(e_j)\in Sym^d(\g)$. 

Thus all Killing tensors with coefficients supported in $V$ are polynomials in left- and right-invariant Killing fields. As corollary, we get

\begin{Th}
    On a compact Lie group $G$ with bi-invariant metric, every Killing tensor is a polynomial in Killing fields.
\end{Th}

\printbibliography

\end{document}